\let\KernelRefStepCounter\refstepcounter
\let\KernelLabel\label
\documentclass[final]{siamltex}
\let\refstepcounter\KernelRefStepCounter
\let\label\KernelLabel
\usepackage[top=2.5cm,bottom=2.5cm,right=2.5cm,left=2.5cm]{geometry}
\usepackage{amsmath,amsfonts,amssymb}
\usepackage{enumitem,graphicx,booktabs,needspace}
\usepackage[section]{placeins}
\usepackage[hidelinks]{hyperref}
\newtheorem{remark}[theorem]{Remark}
\newcommand{\Prim}{\operatorname{Prim}}

\title{A Lagrangian Framework with Faster Ergodic and Nonergodic
	Convergence Rates for Convex Optimization}
\author{
	Bosen Zhang 
	\thanks{School of Mathematics, Jilin University, Changchun 130012, China.
		(email: {\tt zhangbs26@mails.jlu.edu.cn}).}
	\and
	Haiming Song
	\thanks{School of Mathematics, Jilin University, Changchun 130012, China.
		(email: {\tt songhaiming@jlu.edu.cn}).}
	\and
	Xiaowei Pang
	\thanks{School of Mathematical Sciences, Hebei Normal University, Shijiazhuang 050024, China.
		(email: {\tt pangxw21@hebtu.edu.cn}).}
	\and
	Yuran Yang
	\thanks{School of Mathematics, Jilin University, Changchun 130012, China.
		(email: {\tt yangyr24@mails.jlu.edu.cn}).}
}

\date{}

\begin{document}
\maketitle
\begin{abstract}
We develop a unified Lagrangian framework for solving linearly
constrained convex optimization problems and analyzing both
ergodic and nonergodic convergence rates.
The framework is formulated through a weak primal variational
inequality, with the penalty, proximal, and averaging parameters
determined by a prescribed growth sequence $\{s_k\}$.
Under convexity, the existence of a saddle point, and the required
primal-map condition, we establish separate bounds for the absolute
objective error and feasibility residual.
These bounds are of order $\mathcal{O}(s_N^{-1})$ at the weighted
averaged output and $\mathcal{O}(s_{N-1}^{-1})$ at the last primal
iterate, under their respective parameter schedules.
The analysis also derives boundedness of the multiplier sequence
directly from an energy estimate.
Neither strong convexity nor smoothness of the objective function
is required.
Appropriate parameter choices recover the classical
$\mathcal{O}(N^{-1})$ rate and yield polynomial rates
$\mathcal{O}(N^{-p})$ for every fixed $p\geq1$, as well as geometric
rates $\mathcal{O}((1+\eta)^{-N})$ for fixed $\eta>0$.
These guarantees are measured in outer iterations; the faster
rates involve growing penalty parameters and remain conditional
on computing primal updates that satisfy the prescribed
variational inequality.
Numerical experiments on basis pursuit and nonnegative quadratic
programming compare the proposed parameter schedules with existing
accelerated methods and illustrate the effects of parameter growth
and output selection on accuracy, iteration counts, and elapsed time.
\end{abstract}

\section{Introduction}\label{sec:introduction}
We consider the convex optimization problem with linear equality
constraints
\begin{equation}\label{eq:problem}
	\min_{x\in\mathcal X} f(x)
	\qquad\text{subject to}\qquad Ax=b,
\end{equation}
where $\mathcal X\subseteq\mathbb R^n$ is a nonempty closed convex
set, $f:\mathcal X\to(-\infty,+\infty]$ is proper, lower
semicontinuous, and convex, $A\in\mathbb R^{m\times n}$,
and $b\in\mathbb R^m$.
Associated with problem \eqref{eq:problem}, we define the
Lagrangian function
$\mathcal L:\mathcal X\times\mathbb R^m\to(-\infty,+\infty]$ by
\begin{equation}\label{eq:lagrangian}
	\mathcal L(x,\lambda)
	:=f(x)+\langle\lambda,Ax-b\rangle.
\end{equation}
Throughout this paper, we assume that the saddle-point set
$\mathcal S^*$ of the Lagrangian $\mathcal L$ is nonempty.
For any $(x^*,\lambda^*)\in\mathcal S^*$, we have
\begin{equation}\label{eq:saddle-point}
	\mathcal L(x^*,\lambda)
	\leq \mathcal L(x^*,\lambda^*)
	\leq \mathcal L(x,\lambda^*)
	\qquad
	\text{for all }x\in\operatorname{dom}f,\ 
	\lambda\in\mathbb R^m.
\end{equation}

Problem~\eqref{eq:problem} arises in a wide range of applications,
including basis pursuit \cite{ChenDonohoSaunders1998},
consensus models in statistical learning \cite{boyd2011distributed},
low-rank and sparse matrix recovery \cite{Candes2011RPCA},
and regularized imaging \cite{GoldsteinOsher2009}.
Even unconstrained problems can often be reformulated in this form
by introducing auxiliary variables and linear coupling constraints.
Such reformulations separate components of the objective, such as
a smooth loss and a nonsmooth regularizer, or expose a block
structure associated with distributed data
\cite{boyd2011distributed,GoldsteinOsher2009}.

Lagrangian-based methods provide natural tools for
exploiting these structures while enforcing the coupling constraints.
The augmented Lagrangian method (ALM), originally introduced by
Hestenes \cite{Hestenes1969} and Powell \cite{Powell1969},
alternates between minimizing the augmented Lagrangian with
respect to the primal variable and updating the multiplier.
Rockafellar \cite{Rockafellar1976ALM,Rockafellar1976PPA}
subsequently established its connection with the proximal point
algorithm, providing a foundation for its convergence analysis.
To reduce the cost of the primal subproblem, the linearized
augmented Lagrangian method (LALM) replaces the quadratic penalty
term by a local linear approximation together with proximal
regularization; see, for example, \cite{YangYuan2013}.
For problems with separable objectives, the alternating direction
method of multipliers (ADMM) decomposes the primal minimization
into successive block updates
\cite{GabayMercier1976,boyd2011distributed}.
The Chambolle--Pock (CP) algorithm
\cite{chambolle2011cp} exploits a related saddle-point structure
through proximal updates of the primal and dual variables,
combined with extrapolation.
These methods offer different ways to balance the computational
cost of each iteration with the progress toward optimality and
feasibility, motivating the study of their convergence rates.

The subsequent development of complexity analysis has refined both
the error criterion and the output sequence to which a convergence
rate applies.
A central step toward quantitative analysis was the systematic use of
variational inequalities and primal--dual gaps. For a candidate pair
$(u,v)$ and a comparison pair $(x,\lambda)$, define
\begin{equation}\label{eq:comparison-gap}
	\mathcal Q((u,v);(x,\lambda))
	:=\mathcal{L}(u,\lambda)-\mathcal{L}(x,v).
\end{equation}
For convex saddle-point problems, Chambolle and Pock
\cite{chambolle2011cp,chambolle2016ergodic} established an
$O(N^{-1})$ ergodic bound for the restricted primal--dual gap.
In the constant-step-size setting, define
\begin{equation}\label{eq:ergodic-averages}
	\widehat x^N:=\frac1N\sum_{k=1}^{N}x^k,
	\qquad
	\widehat\lambda^N:=\frac1N\sum_{k=1}^{N}\lambda^k,
	\qquad N\geq1.
\end{equation}
For the standard extrapolation rule and admissible step sizes,
their estimate specializes to
\begin{equation}\label{eq:restricted-gap}
	0\leq
	\sup_{\substack{x\in\mathcal X\\\lambda\in\Lambda}}
	\bigl\{L(\widehat x^N,\lambda)
	-L(x,\widehat\lambda^N)\bigr\}
	\leq\frac{C_{\mathcal X,\Lambda}}{N},
\end{equation}
where $\mathcal X\subseteq\operatorname{dom}f$ and
$\Lambda\subseteq\mathbb R^m$ are bounded comparison sets
containing $x^*$ and $\lambda^*$, respectively, and the constant $C_{\mathcal X,\Lambda}$ is independent of $N$. If $\Lambda$ contains a neighborhood of $\lambda^*$, the restricted-gap bound yields
\[
|f(\widehat x^N)-f(x^*)|=\mathcal O(N^{-1}),
\qquad
\|A\widehat x^N-b\|=\mathcal O(N^{-1}).
\]
Another approach derives feasibility bounds from identities
induced by the multiplier update, together with energy estimates
that control the multiplier sequence or an auxiliary dual sequence.
Combining these bounds with a Lagrangian-gap estimate at an
optimal multiplier yields separate bounds for the absolute
objective error and the feasibility residual.
The ergodic bounds discussed above concern averaged outputs
and do not directly imply the same rates for the last iterate.
The last iterate can preserve faster decay that may otherwise be obscured
by averaging, provided that the update rules and parameter
choices support such a rate.
This motivates nonergodic convergence analysis, which seeks
to establish objective and feasibility bounds directly at
the last iterate and to identify algorithmic conditions
that enable faster convergence.

He and Yuan \cite{he2015nonergodic} established a nonergodic
$\mathcal O(N^{-1})$ bound for the squared weighted difference
between successive Douglas--Rachford ADMM iterates.
Davis and Yin \cite{davis2016splitting} developed a systematic
analysis of splitting methods, sharpening squared fixed-point
residual bounds to $o(N^{-1})$ and relating these residuals
to objective and feasibility errors.
In particular, under their assumptions, they obtained
nonergodic $o(N^{-1/2})$ rates for both the absolute objective
error and the feasibility residual norm of ADMM.
Li and Lin \cite{li2019admm} developed an accelerated ADMM
with nonergodic $\mathcal O(N^{-1})$ bounds for the absolute
objective error and the feasibility residual.
Sabach and Teboulle \cite{sabach2022flag} subsequently
introduced the Faster Lagrangian (FLAG) framework.
Its central ingredient is a \emph{nice primal algorithmic map},
which characterizes the primal update through a variational
inequality.
Combining this inequality with suitable multiplier updates
and a recursively generated output sequence yields a common
convergence argument for several Lagrangian methods.
In the general convex setting, FLAG establishes
$\mathcal O(N^{-1})$ objective and feasibility bounds for
its designated output.
This formulation provides a useful starting point for
investigating how more flexible parameter schedules affect
the attainable convergence rate.

Meanwhile, acceleration and parameter adaptation provide further
opportunities to improve convergence rates under general
convexity.
He, Hu, and Fang \cite{he2022inertial} developed inertial
primal--dual methods with nonergodic $\mathcal O(N^{-2})$ objective
and feasibility rates for possibly nonsmooth convex problems.
By incorporating suitable scaling sequences, related methods
achieve adjustable polynomial rates \cite{he2022scaling}
and, under admissible exponential scaling, geometric
error decay \cite{he2025scaled}.
These results demonstrate that the attainable outer-iteration
rate depends on the interaction between the update structure
and the parameter schedule.
A central analytical task is therefore to determine how
parameter growth can be coordinated with the primal and
dual updates while preserving a suitable energy estimate.

In this paper, we address this task by building on the
primal-map viewpoint of FLAG \cite{sabach2022flag}.
We use a prescribed sequence $\{s_k\}_{k\geq0}$ to determine
the parameter schedules and a weak primal variational
inequality to establish the required energy estimates.
This leads to a unified analysis of ergodic and nonergodic
convergence under the standing convexity and saddle-point
assumptions.
Neither strong convexity nor objective smoothness is required.
Our main contributions are summarized as follows.

\begin{enumerate}
	\item[(i)]
	We formulate a weak primal-map condition that accommodates
	variable penalty and proximal parameters.
	Combined with the standard multiplier update, this condition
	yields a common energy estimate for both convergence analyses.
	In particular, boundedness of the multiplier sequence follows
	from this estimate, providing direct control of feasibility
	without an a priori boundedness assumption.
	
	\item[(ii)]
	We prescribe the algorithmic parameters through a growth
	sequence $\{s_k\}$ and establish objective and feasibility
	bounds governed by its reciprocal.
	The resulting ergodic and nonergodic guarantees take the form
	\begin{align*}
		|f(\bar x^N)-f(x^*)|+\|A\bar x^N-b\|
		&=\mathcal O(s_N^{-1}),\\
		|f(x^N)-f(x^*)|+\|Ax^N-b\|
		&=\mathcal O(s_{N-1}^{-1}).
	\end{align*}
	The nonergodic guarantees apply directly to the
	\emph{last primal update} generated by the primal algorithmic
	map, \emph{without averaging over previous iterates}.
	When only this output is required, the auxiliary averaged
	sequence $\{\bar x^k\}$ need not be constructed.
	
	Appropriate choices of $\{s_k\}$ recover
	$\mathcal O(N^{-1})$ convergence and yield
	$\mathcal O(N^{-p})$ rates for every fixed $p\geq1$,
	as well as geometric rates
	$\mathcal O((1+\eta)^{-N})$ for fixed $\eta>0$.
	More general growth sequences are covered whenever the
	corresponding primal updates satisfy the prescribed
	variational inequality.
	
	\item[(iii)]
	We illustrate the framework through numerical experiments
	on basis pursuit and nonnegative quadratic programming.
	Comparisons with existing accelerated methods examine
	the effects of parameter growth and output selection
	on objective accuracy, feasibility, iteration counts,
	and elapsed time.
\end{enumerate}
These guarantees describe convergence with respect to outer
iterations. Their implementation requires primal updates
satisfying the stated variational inequality.

The remainder of this paper is organized as follows.
Section~\ref{sec:framework} introduces the algorithmic framework
and establishes the preliminary lemmas.
Section~\ref{sec3} presents the nonergodic and ergodic
convergence analyses, together with concrete parameter choices
for different growth sequences.
Section~\ref{sec:numerics} reports numerical experiments
on basis pursuit and nonnegative quadratic programming
to illustrate the proposed framework and compare its
performance with existing methods.
Finally, Section~\ref{sec:conclusion} provides concluding remarks.
\section{Algorithm and Preliminaries}\label{sec:framework}
In this section, we introduce the notation used throughout the paper
and define the primal algorithmic map $\Prim_k(x,\lambda)$.
We then present an algorithmic framework for solving
problem~\eqref{eq:problem}. Finally, we establish three preliminary
lemmas for the convergence analysis and verify that the exact
proximal ALM satisfies the primal-map condition.

The norm $\|\cdot\|$ is induced by the inner product $\left\langle\cdot, \cdot\right\rangle$ unless
otherwise stated.
We denote by $\mathbb{S}^n_+$ and $\mathbb{S}^n_{++}$ the sets of all $n\times n$ positive semidefinite and positive definite matrices, respectively. Given $P\in \mathbb{S}^n_+$, $\left\langle x,y\right\rangle_P:=\left\langle x,Py\right\rangle$ and $\|x\|_P:=\sqrt{\left\langle x, x\right\rangle_P}$ denote the induced semi-inner product and seminorm, respectively. For notational convenience, for any $u,v,w\in\mathbb{R}^n$,
we define
\begin{equation}\label{Delta}
	\Delta_P(u,v,w)
	:=\frac{1}{2}\left(
	\|u-v\|_P^2-\|u-w\|_P^2
	\right).
\end{equation}
In the case that $P=I$, we simply denote $\Delta:=\Delta_I$. Recall the following three-point identity, which will be 
frequently used in the subsequent convergence analysis
\begin{equation}\label{three points identity}
	\begin{aligned}
		2\langle u-w,w-v\rangle_P
		&=\|u-v\|_P^2-\|u-w\|_P^2-\|v-w\|_P^2\\
		&=2\Delta_P(u,v,w)-\|v-w\|_P^2.
	\end{aligned}
\end{equation}
Let $\mathcal F:=\{x\in\mathcal X\cap\operatorname{dom}f:Ax=b\}$ denote the feasible set. We introduce the notion of a nice primal algorithmic 
map, originally proposed in \cite{sabach2022flag} to provide 
a unified analytical framework for Lagrangian-based 
algorithms. Here, we extend this notion to accommodate 
a weaker primal-mapping requirement.
\begin{definition}
Given the parameters \(\tau_k, \rho_k > 0\), a primal algorithmic map \(\operatorname{Prim}_k: \mathbb{R}^n \times \mathbb{R}^m \to \mathbb{R}^n\), which is applied on the  \(\mathcal{L}(x, \lambda)\) that generates \(x^+\) via \(x^+ \in \operatorname{Prim}_k(x, \lambda)\) is called nice if there exist matrices \(P, Q \in \mathbb{S}^n_+\) such that for any \(\xi \in \mathcal{F}\) we define
\begin{equation}\label{nice prime map}
	\mathcal{L}(x^+,\lambda) - \mathcal{L}(\xi, \lambda) \leq \tau_k\Delta_P(\xi, x, x^+) - \frac{\tau_k}{2} \|x^+ - x\|_Q^2  - \frac{\rho_k}{2} \|Ax^+ - b\|^2. 
\end{equation}
\end{definition}
\subsection{A unified framework for Lagrangian-based methods}
Now we present the framework of our algorithm as in Algorithm 1.
 Its parameter sequences $\{\tau_k,\rho_k,t_k\}_{k\ge 0}$ are specified in Section $3$ below.

\medskip\noindent
\begin{minipage}{\textwidth}\label{Algorithm}
\hrule\smallskip
\noindent\textbf{Algorithm 1. Lagrangian-based framework}
\smallskip\hrule\smallskip
\noindent\textbf{Input:} $x^0=\bar x^0\in\mathcal X\cap\operatorname{dom}f$,
$\lambda^0\in\mathbb R^m$, and parameter sequences
$\tau_k,\rho_k>0$ and $t_k\geq1$.
\begin{enumerate}[label=\arabic*.,leftmargin=2em,itemsep=1pt,topsep=4pt]
\item For $k=0,1,\ldots,N-1$, compute
\begin{align}
x^{k+1}&\in\Prim_k(x^k,\lambda^k),
\label{eq:primal-update}\\
\lambda^{k+1}&=\lambda^k+\rho_k(Ax^{k+1}-b),
\label{eq:dual-update}\\
\bar x^{k+1}&=(1-t_k^{-1})\bar x^k+t_k^{-1}x^{k+1}.
\label{eq:average-update}
\end{align}
\item Return $\bar x^N$ for the ergodic result or $x^N$ for
the nonergodic result.
\end{enumerate}
\smallskip\hrule
\end{minipage}
\medskip

Our goal is to develop a more general framework for the convergence analysis of Lagrangian-based 
methods, and design parameter selection 
strategies to achieve faster theoretical convergence rates. The following three remarks are presented concerning the proposed algorithm.
\begin{remark}\label{rem:framework}
\begin{enumerate}
	\item[(i)] In the general convex setting of FLAG \cite{sabach2022flag}, the primal algorithmic map condition can be written as
\begin{equation}\label{eq:flag}
	\mathcal{L}(x^+,\lambda) - \mathcal{L}(\xi, \lambda) \leq \tau_k\Delta_P(\xi, x, x^+) - \frac{\tau_k}{2} \|x^+ - x\|_Q^2  - \frac{(1+\delta)\rho_k}{2} \|Ax^+ - b\|^2,
\end{equation}
where $\delta\in(0,1]$. Compared with \eqref{eq:flag}, our condition
\eqref{nice prime map} does not require the additional residual
decrease associated with $\delta>0$. The retained term
$-\rho_k\|Ax^+-b\|^2/2$ is sufficient to cancel the positive
residual term arising from the standard multiplier update,
yielding the energy estimate used in our analysis. Thus, for the
same parameters and metric matrices, our primal mapping
requirement is weaker.
Together with parameter schedules determined by a prescribed
sequence $\{s_k\}_{k\geq0}$, this condition provides convergence
bounds for both the averaged output and the last primal
iterate, provided that the condition holds at every iteration.
\item[(ii)]
The sequence $\{\bar x^k\}_{k\geq0}$ serves solely as the
ergodic output and does not enter the primal or multiplier
updates.
When only the nonergodic output $x^N$ is required, the averaging
step can therefore be omitted, and the algorithm only updates
$x^k$ and $\lambda^k$.
In particular, the nonergodic guarantees concern the last
primal iterate directly, without averaging over previous iterates.

\item[(iii)]
Under the ergodic parameter policy, choose
\[
t_k=k+1,\qquad
\tau_k=\tau_0,\qquad
\rho_k=\rho_0.
\]
The primal and dual parameters are therefore constant, and
the averaging update reduces to
\[
\bar x^N=\frac1N\sum_{k=1}^{N}x^k,
\qquad N\geq1.
\]
With this choice, our convergence bounds recover the classical
$\mathcal O(N^{-1})$ ergodic rate for both the absolute
objective error and the feasibility residual:
\[
|f(\bar x^N)-f(x^*)|=\mathcal O(N^{-1}),
\qquad
\|A\bar x^N-b\|=\mathcal O(N^{-1}).
\]
\end{enumerate}
\end{remark}
\subsection{Preliminary Lemmas}
Before presenting the preliminary lemmas, we introduce some notation.
Fix a saddle point $(x^*,\lambda^*)\in\mathcal S^*$.
For each $\lambda\in\mathbb R^m$, define the Lagrangian gap
\begin{equation}\label{L-gap}
	G_\lambda(x)
	:=\mathcal L(x,\lambda)-\mathcal L(x^*,\lambda),
	\qquad x\in\mathcal X\cap\operatorname{dom}f.
\end{equation}
Since $Ax^*=b$, we have $\mathcal L(x^*,\lambda)=f(x^*)$.
In particular, at the optimal multiplier $\lambda^*$, we write
\[
g_k:=G_{\lambda^*}(x^k)
=\mathcal L(x^k,\lambda^*)-f(x^*)\geq0,
\]
where the nonnegativity follows from the saddle-point inequality.

The following lemma relates the Lagrangian gap at the averaged
iterate to that at the primal update.

\begin{lemma}\label{lemma1}
	Let $\{x^k\}_{k\geq0}$ and $\{\bar x^k\}_{k\geq0}$ be generated
	by the above framework, with $t_k\geq1$ for every $k\geq0$.
	Then, for every $k\geq0$ and $\lambda\in\mathbb R^m$,
	\begin{equation}
		G_\lambda(\bar x^{k+1})
		-(1-t_k^{-1})G_\lambda(\bar x^k)
		\leq t_k^{-1}G_\lambda(x^{k+1}).
	\end{equation}
\end{lemma}

\begin{proof}
	Since $t_k\geq1$, the coefficients $1-t_k^{-1}$ and $t_k^{-1}$
	are nonnegative and sum to one.
	Thus, by \eqref{eq:average-update} and the convexity of $f$,
	\begin{equation}\label{convexity of f}
		f(\bar x^{k+1})
		\leq (1-t_k^{-1})f(\bar x^k)
		+t_k^{-1}f(x^{k+1}).
	\end{equation}
	Moreover, the affine structure of the constraint gives
	\begin{equation}\label{inner}
		\begin{split}
			\langle\lambda,A\bar x^{k+1}-b\rangle
			={}&(1-t_k^{-1})
			\langle\lambda,A\bar x^k-b\rangle+t_k^{-1}
			\langle\lambda,Ax^{k+1}-b\rangle.
		\end{split}
	\end{equation}
	Adding \eqref{convexity of f} and \eqref{inner}, and subtracting
	$\mathcal L(x^*,\lambda)$ from both sides, yields
	\begin{equation}\label{L(barx)}
		G_\lambda(\bar x^{k+1})
		\leq (1-t_k^{-1})G_\lambda(\bar x^k)
		+t_k^{-1}G_\lambda(x^{k+1}),
	\end{equation}
	because the two coefficients sum to one.
	Rearranging this inequality proves the claim.
\end{proof}

The preceding lemma relates the Lagrangian gap at the averaged iterate
to that at the primal update. Combining this relation with the primal
variational inequality and the multiplier update yields the following
one-step estimates for both outputs.
\begin{lemma}\label{lemma2}
	Let $\{(x^k,\bar x^k,\lambda^k)\}_{k\geq0}$ be generated by the
	above framework, with $t_k\geq1$ and each primal update
	satisfying \eqref{nice prime map}.
	For every $k\geq0$ and $\lambda\in\mathbb R^m$,
	\begin{equation}\label{eq:primal-gap}
		G_\lambda(x^{k+1})
		\leq\tau_k\Delta_P(x^*,x^k,x^{k+1})
		+\frac{1}{\rho_k}\Delta(\lambda,\lambda^k,\lambda^{k+1}),
	\end{equation}
	and
	\begin{equation}\label{eq:lemma2}
		\begin{aligned}
			G_\lambda(\bar x^{k+1})-(1-t_k^{-1})G_\lambda(\bar x^k)\leq\frac{\tau_k}{t_k}\Delta_P(x^*,x^k,x^{k+1})
			+\frac{1}{t_k\rho_k}\Delta(\lambda,\lambda^k,\lambda^{k+1}).
		\end{aligned}
	\end{equation}
\end{lemma}
\begin{proof}
	Fix $k\geq0$ and $\lambda\in\mathbb R^m$.
	Apply \eqref{nice prime map} at $(x^k,\lambda^k)$ with
	comparison point $\xi=x^*$. Since $Q\succeq0$, we may drop
	the nonpositive term $-\tau_k\|x^{k+1}-x^k\|_Q^2/2$.
	Using $Ax^*=b$ and adding
	$\langle\lambda-\lambda^k,Ax^{k+1}-b\rangle$ to both sides
	yields
	\begin{equation}\label{eq:shifted-VI}
		\begin{aligned}
			G_\lambda(x^{k+1})
			&\leq\tau_k\Delta_P(x^*,x^k,x^{k+1})
			-\frac{\rho_k}{2}\|Ax^{k+1}-b\|^2+\langle\lambda-\lambda^k,Ax^{k+1}-b\rangle.
		\end{aligned}
	\end{equation}
	By the multiplier update \eqref{eq:dual-update} and the
	definition of $\Delta$, we have
	\begin{equation}
		\begin{aligned}
			\langle\lambda-\lambda^k,Ax^{k+1}-b\rangle
			&=\frac{1}{\rho_k}
			\langle\lambda-\lambda^k,\lambda^{k+1}-\lambda^k\rangle\\
			&=\frac{1}{\rho_k}\Delta(\lambda,\lambda^k,\lambda^{k+1})
			+\frac{\rho_k}{2}\|Ax^{k+1}-b\|^2.
		\end{aligned}
	\end{equation}
	Substituting this equality into \eqref{eq:shifted-VI} cancels the
	residual terms and proves \eqref{eq:primal-gap}.
	Multiplying \eqref{eq:primal-gap} by $t_k^{-1}$ and applying
	Lemma~\ref{lemma1} yields \eqref{eq:lemma2}.
\end{proof}

\begin{lemma}\label{lemma2.3}
	Let $p\geq1$ be fixed, and let $\{t_k\}_{k\geq0}$ be the
	positive sequence generated from $t_0=1$ by
	\[
	t_k^p-t_k^{p-1}=t_{k-1}^p,\qquad k\geq1.
	\]
	Then, for every $k\geq0$, the following statements hold:
	\begin{enumerate}
		\item[(i)] If \(p = 1\), then \(t_k = k + 1\).
		\item[(ii)] If \(p > 1\), then
		\[
		t_k \ge 1 + \frac{k}{p} \ge \frac{k + 1}{p}.
		\]
	\end{enumerate}
\end{lemma}

\begin{proof}
	The first assertion follows directly from the recurrence.
	For $p>1$, the function $s\mapsto s^{p-1}(s-1)$ is strictly
	increasing from zero to infinity on $[1,\infty)$.
	Hence, the defining recurrence has a unique solution
	$t_{k+1}>t_k\geq1$ for every $k\geq0$.
	By the mean value theorem, there exists
	$\xi_k\in(t_k,t_{k+1})$ such that
	\[
	t_{k+1}^{p-1} = t_{k+1}^p - t_k^p = p\xi_k^{p-1}(t_{k+1} - t_k) \le pt_{k+1}^{p-1}(t_{k+1} - t_k).
	\]
	Thus \(t_{k+1} - t_k \ge 1/p\). Summing this inequality and using \(t_0 = 1\) gives
	\[
	t_k \ge 1 + \frac{k}{p} \ge \frac{k + 1}{p},
	\]
	as required.
\end{proof}

We next verify that the exact proximal ALM provides a concrete
realization of the primal map.
\begin{proposition}\label{prop:proximal-alm-map}
	Let $k\geq0$, $\tau_k,\rho_k>0$, and
	$(x,\lambda)\in(\mathcal X\cap\operatorname{dom}f)\times\mathbb R^m$.
	Suppose that $x^+$ solves
	\begin{equation}\label{eq:exact-proximal-alm}
		x^+\in\arg\min_{u\in\mathcal X}
		\left\{
		\mathcal L(u,\lambda)
		+\frac{\rho_k}{2}\|Au-b\|^2
		+\frac{\tau_k}{2}\|u-x\|^2
		\right\}.
	\end{equation}
	Then, for every $\xi\in\mathcal F$,
	\begin{equation}\label{eq:proximal-alm-primal-bound}
		\begin{aligned}
			\mathcal L(x^+,\lambda)-\mathcal L(\xi,\lambda)
			&\leq\tau_k\Delta_I(\xi,x,x^+)
			-\frac{\tau_k}{2}\|x^+-x\|^2\\
			&\quad-\rho_k\|Ax^+-b\|^2.
		\end{aligned}
	\end{equation}
	Consequently, this update satisfies \eqref{nice prime map}
	with $P=Q=I$.
\end{proposition}
\begin{proof}
	Fix $\xi\in\mathcal F$.
	The convex optimality condition for \eqref{eq:exact-proximal-alm}
	gives
	\[
	\begin{aligned}
		f(x^+)-f(\xi)
		+\langle\lambda+\rho_k(Ax^+-b),A(x^+-\xi)\rangle
		\leq\tau_k\langle x^+-x,\xi-x^+\rangle.
	\end{aligned}
	\]
	Since $A\xi=b$, the left-hand side equals
	$\mathcal L(x^+,\lambda)-\mathcal L(\xi,\lambda)
	+\rho_k\|Ax^+-b\|^2$.
	The three-point identity \eqref{three points identity} yields
	\[
	\langle x^+-x,\xi-x^+\rangle
	=\Delta_I(\xi,x,x^+)-\frac12\|x^+-x\|^2.
	\]
	Combining these relations proves
	\eqref{eq:proximal-alm-primal-bound}. Finally,
	$-\rho_k\|Ax^+-b\|^2\leq-\rho_k\|Ax^+-b\|^2/2$,
	so \eqref{nice prime map} holds with $P=Q=I$.
\end{proof}

\section{Convergence analysis}\label{sec3}
This section first presents the nonergodic convergence analysis in
Section~\ref{sec:nonergodic}, followed by the ergodic analysis in
Section~\ref{sec:ergodic}. Both analyses estimate the absolute
objective error and the feasibility residual norm. These errors
are evaluated at the last primal iterate $x^k$ for the nonergodic
result and at the averaged output $\bar x^k$ for the ergodic result.

\subsection{Nonergodic convergence analysis}\label{sec:nonergodic}
%
To establish the nonergodic convergence rate, let
$\{s_k\}_{k\geq0}$ be a prescribed sequence of positive weights
satisfying
\begin{equation}\label{eq:nonergodic-weight-sequence}
	s_0=1,\qquad
	s_k>0,\qquad
	\lim_{k\to\infty}s_k=+\infty.
\end{equation}
The primal and dual step sizes are chosen in terms of this
sequence, as specified in the following theorem.
\begin{theorem}\label{thm:nonergodic}
	Under the standing convexity and saddle-point assumptions,
	let $\{x^k\}_{k\geq0}$ and $\{\lambda^k\}_{k\geq0}$ be
	generated by Algorithm~1, with each primal update satisfying
	\eqref{nice prime map}. Let $\{s_k\}_{k\geq0}$ satisfy
	\eqref{eq:nonergodic-weight-sequence}.
	For fixed constants $\tau_0,\rho_0>0$, choose
	\begin{equation}\label{nonergodic parameters}
		\tau_k=\frac{\tau_0}{s_k},\qquad
		\rho_k=\rho_0s_k,\qquad k\geq0.
	\end{equation}
	Then, for any fixed saddle point $(x^*,\lambda^*)\in\mathcal S^*$
	and every $N\geq1$,
	\begin{align}
		|f(x^N)-f(x^*)|
		&\leq\frac{B_0^2+4B_0\|\lambda^*\|}
		{2\rho_0s_{N-1}},\\
		\|Ax^N-b\|
		&\leq\frac{2B_0}{\rho_0s_{N-1}},
	\end{align}
	where
	\[
	B_0:=\left(
	\rho_0\tau_0\|x^0-x^*\|_P^2
	+\|\lambda^0-\lambda^*\|^2
	\right)^{1/2}.
	\]
\end{theorem}
	\begin{proof}
	Taking $\lambda=\lambda^*$ in
	\eqref{eq:primal-gap}, and multiplying by $s_k$, yields
	\begin{equation}\label{eq:no-extrapolation-gap-step}
		s_kg_{k+1}
		\leq
		\tau_0\Delta_P(x^*,x^k,x^{k+1})
		+\frac{1}{\rho_0}
		\Delta(\lambda^*,\lambda^k,\lambda^{k+1}).
	\end{equation}
	Define
	\begin{equation}\label{eq:no-extrapolation-energy}
		E_k:=
		\frac{\tau_0}{2}\|x^k-x^*\|_P^2
		+\frac{1}{2\rho_0}\|\lambda^k-\lambda^*\|^2.
	\end{equation}
	By the definitions of $\Delta_P$ and $\Delta$,
	\eqref{eq:no-extrapolation-gap-step} becomes
	\begin{equation}\label{eq:no-extrapolation-descent}
		s_kg_{k+1}+E_{k+1}\leq E_k.
	\end{equation}
	Since $g_{k+1}\geq0$ and $P\succeq0$, we obtain
	\[
	0\leq E_{k+1}\leq E_k\leq E_0,
	\qquad k\geq0.
	\]
	Set
	\begin{equation}\label{eq:no-extrapolation-B0}
		B_0:=\sqrt{2\rho_0E_0}
		=
		\left(
		\rho_0\tau_0\|x^0-x^*\|_P^2
		+\|\lambda^0-\lambda^*\|^2
		\right)^{1/2}.
	\end{equation}
	It follows that
	\begin{equation}\label{eq:no-extrapolation-dual-bound}
		\|\lambda^k-\lambda^*\|
		\leq\sqrt{2\rho_0E_k}
		\leq B_0,
		\qquad k\geq0.
	\end{equation}
	Thus, boundedness of the multiplier sequence follows from
	the energy estimate.
	For any $N\geq1$, applying
	\eqref{eq:no-extrapolation-descent} with $k=N-1$ gives
	\[
	s_{N-1}g_N
	\leq E_{N-1}-E_N
	\leq E_0.
	\]
	Consequently,
	\begin{equation}\label{eq:no-extrapolation-last-gap}
		0\leq g_N
		\leq\frac{E_0}{s_{N-1}}
		=\frac{B_0^2}{2\rho_0s_{N-1}}.
	\end{equation}
	To estimate the feasibility residual, use the multiplier
	update to write
	\[
	Ax^N-b
	=\frac{\lambda^N-\lambda^{N-1}}
	{\rho_0s_{N-1}}.
	\]
	Combining this identity with
	\eqref{eq:no-extrapolation-dual-bound}, we obtain
	\begin{equation}\label{eq:no-extrapolation-feasibility}
		\begin{aligned}
			\|Ax^N-b\|
			&\leq
			\frac{
				\|\lambda^N-\lambda^*\|
				+\|\lambda^{N-1}-\lambda^*\|
			}{\rho_0s_{N-1}}\\
			&\leq
			\frac{2B_0}{\rho_0s_{N-1}}.
		\end{aligned}
	\end{equation}
	Finally, feasibility of $x^*$ implies
	\[
	f(x^N)-f(x^*)
	=g_N-\langle\lambda^*,Ax^N-b\rangle.
	\]
	Since $g_N\geq0$, the Cauchy--Schwarz inequality,
	\eqref{eq:no-extrapolation-last-gap}, and
	\eqref{eq:no-extrapolation-feasibility} yield
	\begin{equation}\label{eq:no-extrapolation-objective}
		\begin{aligned}
			|f(x^N)-f(x^*)|
			&\leq
			g_N+\|\lambda^*\|\,\|Ax^N-b\|\\
			&
			\le
			\frac{B_0^2+4B_0\|\lambda^*\|}
			{2\rho_0s_{N-1}},
		\end{aligned}
	\end{equation}
	Hence, both the absolute objective error and the feasibility
	residual converge to zero at the nonergodic rate
	$\mathcal O(s_{N-1}^{-1})$.
\end{proof}	

Under the parameter choices in \eqref{nonergodic parameters},
the sequence $\{s_k\}_{k\geq0}$ determines both $\{\tau_k\}_{k\geq0}$
and $\{\rho_k\}_{k\geq0}$, with its reciprocal specifying the target
nonergodic convergence rate $\mathcal{O}(s_k^{-1})$.
In the following corollary, we provide concrete choices of
$\{s_k\}_{k\geq0}$ and the associated step-size policies satisfying
\eqref{nonergodic parameters}, and establish the corresponding
nonergodic convergence rates for the proposed framework.
\begin{corollary}\label{cor:nonergodic-choices}
	Under the assumptions of Theorem~\ref{thm:nonergodic},
	the following parameter choices yield the corresponding nonergodic
	convergence rates.
	\begin{enumerate}[label=(\roman*),leftmargin=2em]
		
		\item Let $p\geq1$ be fixed, and let $\{t_k\}_{k\geq0}$
		be the positive sequence generated from $t_0=1$ by
		\[
		t_k^p-t_{k-1}^p=t_k^{p-1},
		\qquad k\geq1.
		\]
		Choose
		\[
		s_k=t_k^p,\qquad
		\tau_k=\frac{\tau_0}{t_k^p},\qquad
		\rho_k=\rho_0t_k^p,
		\qquad k\geq0.
		\]
		Then the last iterate $x^N$ satisfies
		\[
		|f(x^N)-f(x^*)|
		=\mathcal{O}\left(\frac{p^p}{N^p}\right),
		\qquad
		\|Ax^N-b\|
		=\mathcal{O}\left(\frac{p^p}{N^p}\right).
		\]
		
		\item Let $s_0=1$ and $s_k=k^p$ for $k\geq1$,
		where $p\geq1$ is fixed. Choose
		\[
		\tau_k=\frac{\tau_0}{k^p},
		\qquad
		\rho_k=\rho_0k^p,
		\qquad k\geq1.
		\]
		Then the last iterate $x^N$ satisfies
		\[
		|f(x^N)-f(x^*)|=\mathcal{O}(N^{-p}),
		\qquad
		\|Ax^N-b\|=\mathcal{O}(N^{-p}).
		\]
		
		\item Let $s_k=(1+\eta)^k$ for all $k\geq0$,
		where $\eta>0$ is fixed. Choose
		\[
		\tau_k=\frac{\tau_0}{(1+\eta)^k},
		\qquad
		\rho_k=\rho_0(1+\eta)^k,
		\qquad k\geq0.
		\]
		Then the last iterate $x^N$ satisfies
		\[
		|f(x^N)-f(x^*)|
		=\mathcal{O}\bigl((1+\eta)^{-N}\bigr),
		\qquad
		\|Ax^N-b\|
		=\mathcal{O}\bigl((1+\eta)^{-N}\bigr).
		\]
		
	\end{enumerate}
\end{corollary}

\begin{proof}
	By Theorem~\ref{thm:nonergodic}, there exist constants
	$C_f,C_r\geq0$, independent of $N$, such that
	\begin{equation}\label{eq:nonergodic-common-bound}
		|f(x^N)-f(x^*)|
		\leq\frac{C_f}{s_{N-1}},
		\qquad
		\|Ax^N-b\|
		\leq\frac{C_r}{s_{N-1}},
		\qquad N\geq1.
	\end{equation}
	It therefore suffices to estimate $s_{N-1}^{-1}$
	for each parameter choice.
	
	\smallskip
	\noindent\emph{(i)}
	By Lemma~\ref{lemma2.3}, $t_k\geq1+k/p$ for every $k\geq0$.
	Consequently, for every $N\geq1$,
	\[
	s_{N-1}=t_{N-1}^p
	\geq\left(\frac{N+p-1}{p}\right)^p
	\geq\frac{N^p}{p^p},
	\]
	where the last inequality follows from $p\geq1$.
	Substituting this estimate into
	\eqref{eq:nonergodic-common-bound} yields
	\[
	|f(x^N)-f(x^*)|
	\leq\frac{C_fp^p}{N^p},
	\qquad
	\|Ax^N-b\|
	\leq\frac{C_rp^p}{N^p},
	\]
	which proves the first assertion.
	
	\smallskip
	\noindent\emph{(ii)}
	For every $N\geq2$, we have
	$s_{N-1}=(N-1)^p$. Hence,
	\eqref{eq:nonergodic-common-bound} gives
	\[
	|f(x^N)-f(x^*)|
	\leq\frac{C_f}{(N-1)^p},
	\qquad
	\|Ax^N-b\|
	\leq\frac{C_r}{(N-1)^p}.
	\]
	Since $N-1\geq N/2$ for $N\geq2$,
	\[
	\frac{1}{(N-1)^p}\leq\frac{2^p}{N^p}.
	\]
	For fixed $p$, both errors are therefore
	$\mathcal{O}(N^{-p})$.
	
	\smallskip
	\noindent\emph{(iii)}
	For $s_k=(1+\eta)^k$,
	\[
	\frac{1}{s_{N-1}}
	=(1+\eta)^{-(N-1)}
	=(1+\eta)(1+\eta)^{-N}.
	\]
	Applying \eqref{eq:nonergodic-common-bound}, we obtain
	\[
	|f(x^N)-f(x^*)|
	\leq C_f(1+\eta)(1+\eta)^{-N},
	\qquad
	\|Ax^N-b\|
	\leq C_r(1+\eta)(1+\eta)^{-N}.
	\]
	Since $\eta>0$ is fixed, both errors are
	$\mathcal{O}\bigl((1+\eta)^{-N}\bigr)$.
\end{proof}

\subsection{Ergodic rate of convergence}\label{sec:ergodic}

Throughout this subsection, let $\{s_k\}_{k\geq0}$ be a
prescribed weight sequence satisfying
\begin{equation}\label{eq:ergodic-weight-sequence}
\begin{gathered}
    s_0=0,\qquad s_1=1,\qquad
    s_{k+1}>s_k,\qquad
    \lim_{k\to\infty}s_k=+\infty.
\end{gathered}
\end{equation}
The strict increase ensures that the increments $s_{k+1}-s_k$
are positive. The condition $s_0=0$ eliminates the initial gap
term when the weighted one-step inequalities are summed, while
the normalization $s_1=1$ makes the initial parameter values
agree with $\tau_0$ and $\rho_0$. The following theorem shows
that the absolute objective error and the feasibility residual
of the averaged output are bounded by constant multiples of
$s_N^{-1}$.

\begin{theorem}\label{thm:objective-bound}
	Under the standing convexity and saddle-point assumptions,
	suppose that each primal update satisfies \eqref{nice prime map}.
	Let $\{s_k\}_{k\geq0}$ satisfy
	\eqref{eq:ergodic-weight-sequence}.
	For fixed constants $\tau_0,\rho_0>0$, for every
	$k\geq0$, we set
	\begin{equation}\label{ergodic paramter update}
		t_k=\frac{s_{k+1}}{s_{k+1}-s_k},
		\qquad
		\tau_k=\frac{\tau_0}{s_{k+1}-s_k},
		\qquad
		\rho_k=\rho_0(s_{k+1}-s_k).
	\end{equation}
	Let
	$\{(x^k,\bar x^k,\lambda^k)\}_{k\geq0}$
	be generated by the above framework with these parameters.
	Then, for any fixed saddle point $(x^*,\lambda^*)$ and
	every $N\geq1$,
	\begin{align}
		\|A\bar x^N-b\|
		&\leq\frac{C(x^*,\lambda^*)}{s_N},
		\label{eq:feasibility-rate}\\
		|f(\bar x^N)-f(x^*)|
		&\leq
		\frac{\max\{1,\|\lambda^*\|\}
			C(x^*,\lambda^*)}{s_N},
		\label{eq:absolute-objective-rate}
	\end{align}
	where
	\[
	C(x^*,\lambda^*)
	:=
	\frac{\tau_0}{2}\|x^*-x^0\|_P^2
	+\frac{(\|\lambda^*-\lambda^0\|+1)^2}{2\rho_0}.
	\]
\end{theorem}

\begin{proof}
	For an arbitrary comparison multiplier $\lambda\in\mathbb R^m$,
	\eqref{eq:primal-gap} gives
	\[
	G_\lambda(x^{k+1})
	\leq
	\tau_k\Delta_P(x^*,x^k,x^{k+1})
	+\frac1{\rho_k}
	\Delta(\lambda,\lambda^k,\lambda^{k+1}).
	\]
	By Lemma~\ref{lemma1},
	\[
	G_\lambda(\bar x^{k+1})
	\leq
	(1-t_k^{-1})G_\lambda(\bar x^k)
	+t_k^{-1}G_\lambda(x^{k+1}).
	\]
	The parameter policy \eqref{ergodic paramter update}
	ensures that
	\[
	s_{k+1}(1-t_k^{-1})=s_k,
	\qquad
	s_{k+1}t_k^{-1}=s_{k+1}-s_k.
	\]
	Combining these relations, we obtain
	\begin{equation}
		\begin{aligned}
			s_{k+1}G_\lambda(\bar x^{k+1})
			-s_kG_\lambda(\bar x^k)
			&\leq
			(s_{k+1}-s_k)G_\lambda(x^{k+1})\\
			&\leq
			(s_{k+1}-s_k)
			\left[
			\tau_k\Delta_P(x^*,x^k,x^{k+1})
			+\frac1{\rho_k}
			\Delta(\lambda,\lambda^k,\lambda^{k+1})
			\right]\\
			&=
			\tau_0\Delta_P(x^*,x^k,x^{k+1})
			+\frac1{\rho_0}
			\Delta(\lambda,\lambda^k,\lambda^{k+1}).
		\end{aligned}
	\end{equation}
	Summing from $k=0$ to $N-1$ and using $s_0=0$ yields
	\begin{equation}\label{eq:telescoped-bound}
		\begin{aligned}
			s_NG_\lambda(\bar x^N)
			&\leq
			\frac{\tau_0}{2}
			\left(
			\|x^*-x^0\|_P^2-\|x^*-x^N\|_P^2
			\right)+
			\frac1{2\rho_0}
			\left(
			\|\lambda-\lambda^0\|^2
			-\|\lambda-\lambda^N\|^2
			\right)\\
			&\leq
			\frac{\tau_0}{2}\|x^*-x^0\|_P^2
			+\frac1{2\rho_0}\|\lambda-\lambda^0\|^2,
		\end{aligned}
	\end{equation}
	where the last inequality follows from $P\succeq0$.
	
	To derive separate bounds on the objective error and
	feasibility residual, define
	\[
	r_N:=A\bar x^N-b,
	\qquad
	\bar g_N:=\mathcal L(\bar x^N,\lambda^*)-f(x^*).
	\]
	The saddle-point property \eqref{eq:saddle-point}
	implies $\bar g_N\geq0$.
	If $r_N\neq0$, choose the comparison multiplier
	\[
	\lambda=\lambda^*+\frac{r_N}{\|r_N\|};
	\]
	otherwise, choose $\lambda=\lambda^*$.
	Since $Ax^*=b$, in either case we have
	\[
	\begin{aligned}
		G_\lambda(\bar x^N)
		&=\bar g_N+\langle\lambda-\lambda^*,r_N\rangle\\
		&=\bar g_N+\|r_N\|,
	\end{aligned}
	\]
	and
	\[
	\|\lambda-\lambda^0\|
	\leq\|\lambda^*-\lambda^0\|+1.
	\]
	Substituting this choice into
	\eqref{eq:telescoped-bound} gives
	\[
	0\leq \bar g_N+\|r_N\|
	\leq\frac{C(x^*,\lambda^*)}{s_N}.
	\]
	Because $\bar g_N\geq0$, the feasibility estimate
	\eqref{eq:feasibility-rate} follows immediately.
	
	Finally,
	\[
	f(\bar x^N)-f(x^*)
	=\bar g_N-\langle\lambda^*,r_N\rangle.
	\]
	Hence, by the Cauchy--Schwarz inequality,
	\[
	\begin{aligned}
		|f(\bar x^N)-f(x^*)|
		&\leq \bar g_N+\|\lambda^*\|\,\|r_N\|\\
		&\leq
		\max\{1,\|\lambda^*\|\}
		\bigl(\bar g_N+\|r_N\|\bigr)\\
		&\leq
		\frac{\max\{1,\|\lambda^*\|\}
			C(x^*,\lambda^*)}{s_N}.
	\end{aligned}
	\]
	This proves \eqref{eq:absolute-objective-rate}.
\end{proof}

Theorem~\ref{thm:objective-bound} establishes an
ergodic convergence bound for general convex problems,
with the rate determined by the reciprocal of $s_N$.
Once $\{s_k\}_{k\geq0}$ and the positive constants
$\tau_0,\rho_0$ are prescribed, the parameter sequences
$\{t_k,\tau_k,\rho_k\}_{k\geq0}$ are determined by
\eqref{ergodic paramter update}.
Moreover, the averaging update gives
\[
s_{k+1}\bar x^{k+1}
=s_k\bar x^k+(s_{k+1}-s_k)x^{k+1}.
\]
Summing this identity and using $s_0=0$, we obtain
\begin{equation}\label{eq:ergodic-cor-average}
\bar x^N
=\frac1{s_N}
\sum_{k=0}^{N-1}(s_{k+1}-s_k)x^{k+1}.
\end{equation}
The following corollary illustrates three parameter
policies and their corresponding rates.
For brevity, write
\[
C_*:=C(x^*,\lambda^*),
\qquad
M_*:=\max\{1,\|\lambda^*\|\}.
\]

\begin{corollary}\label{cor:ergodic-choices}
	Under the assumptions of Theorem~\ref{thm:objective-bound},
	the following parameter
	choices yield the corresponding ergodic convergence rates.
	\begin{enumerate}[label=(\roman*),leftmargin=2em]
		\item
		Let $s_k=k$ for all $k\geq0$. Choose
		\[
		t_k=k+1,
		\qquad
		\tau_k=\tau_0,
		\qquad
		\rho_k=\rho_0,
		\qquad k\geq0.
		\]
		Then
		\[
		\bar x^N=\frac1N\sum_{k=1}^{N}x^k,
		\]
		and, for every $N\geq1$,
		\[
		\|A\bar x^N-b\|
		\leq\frac{C_*}{N},
		\qquad
		|f(\bar x^N)-f(x^*)|
		\leq\frac{M_*C_*}{N}.
		\]
		Thus, constant proximal and penalty parameters, together
		with uniform averaging, recover the classical
		$\mathcal O(N^{-1})$ ergodic rate.
		
		\item
		Let $p\geq1$ be fixed, and generate the positive sequence
		$\{t_k\}_{k\geq0}$ from $t_0=1$ by
		\[
		t_k^p-t_{k-1}^p=t_k^{p-1},
		\qquad k\geq1.
		\]
		Set
		\[
		s_0=0,
		\qquad
		s_{k+1}=t_k^p,
		\qquad
		\tau_k=\frac{\tau_0}{t_k^{p-1}},
		\qquad
		\rho_k=\rho_0t_k^{p-1},
		\qquad k\geq0.
		\]
		Then
		\[
		\bar x^N
		=\frac1{t_{N-1}^p}
		\sum_{k=0}^{N-1}t_k^{p-1}x^{k+1},
		\]
		and, for every $N\geq1$,
		\begin{align*}
			\|A\bar x^N-b\|
			&\leq\frac{C_*p^p}{(N+p-1)^p},\\
			|f(\bar x^N)-f(x^*)|
			&\leq\frac{M_*C_*p^p}{(N+p-1)^p}.
		\end{align*}
		Consequently, both errors admit a weighted ergodic rate
		of $\mathcal O(N^{-p})$ for every fixed $p\geq1$.
		In particular, $p=1$ recovers the classical parameter
		policy and convergence bounds in~\textup{(i)}, whereas
		$p=2$ yields an $\mathcal O(N^{-2})$ ergodic rate.
		
		\item
		Let $\eta>0$ be fixed, set $q:=1+\eta$, and choose
		\[
		s_k=\frac{q^k-1}{q-1},
		\qquad k\geq0.
		\]
		The corresponding parameters are
		\[
		t_k=\frac{q^{k+1}-1}{(q-1)q^k},
		\qquad
		\tau_k=\tau_0q^{-k},
		\qquad
		\rho_k=\rho_0q^k,
		\qquad k\geq0.
		\]
		Then
		\[
		\bar x^N
		=\frac{q-1}{q^N-1}
		\sum_{k=0}^{N-1}q^kx^{k+1},
		\]
		and, for every $N\geq1$,
		\begin{align*}
			\|A\bar x^N-b\|
			&\leq\frac{(q-1)C_*}{q^N-1},\\
			|f(\bar x^N)-f(x^*)|
			&\leq\frac{(q-1)M_*C_*}{q^N-1}.
		\end{align*}
		Hence, both errors admit an ergodic geometric rate of
		$\mathcal O((1+\eta)^{-N})$.
		
	\end{enumerate}
\end{corollary}

\begin{proof}
	By Theorem~\ref{thm:objective-bound}, it suffices to
	verify the parameter conditions and estimate $s_N^{-1}$.
	For each choice, let
	\[
	a_k:=s_{k+1}-s_k.
	\]
	The parameter policy \eqref{ergodic paramter update}
	requires
	\[
	t_k=\frac{s_{k+1}}{a_k},
	\qquad
	\tau_k=\frac{\tau_0}{a_k},
	\qquad
	\rho_k=\rho_0a_k.
	\]
	The corresponding averaged output is given by
	\eqref{eq:ergodic-cor-average}.
	The theorem therefore provides
	\begin{equation}\label{eq:ergodic-cor-bound}
		\|A\bar x^N-b\|
		\leq\frac{C_*}{s_N},
		\qquad
		|f(\bar x^N)-f(x^*)|
		\leq\frac{M_*C_*}{s_N}.
	\end{equation}
	
	\smallskip
	\noindent\emph{(i)}
	For $s_k=k$, we have $a_k=1$.
	The parameter formulas, uniform averaging identity,
	and $\mathcal O(N^{-1})$ bounds follow directly from
	\eqref{eq:ergodic-cor-average} and
	\eqref{eq:ergodic-cor-bound}.
	
	\smallskip
	\noindent\emph{(ii)}
	The initialization and scalar recurrence imply
	\[
	s_{k+1}-s_k=t_k^{p-1},
	\qquad k\geq0.
	\]
	Thus, the stated parameters satisfy
	\eqref{ergodic paramter update}, and
	\eqref{eq:ergodic-cor-average} gives the asserted
	weighted average.
	
	By Lemma~\ref{lemma2.3}, $t_{N-1}\geq1+(N-1)/p$.
	Therefore,
	\[
	s_N=t_{N-1}^p
	\geq\left(\frac{N+p-1}{p}\right)^p.
	\]
	Substitution into \eqref{eq:ergodic-cor-bound}
	proves the stated estimates.
	
	When $p=1$, Lemma~\ref{lemma2.3}\textup{(i)} gives
	$t_k=k+1$, and hence
	\[
	t_k=k+1,
	\qquad
	s_k=k,
	\qquad
	\tau_k=\tau_0,
	\qquad
	\rho_k=\rho_0.
	\]
	Hence, this choice coincides exactly with~\textup{(i)}.
	
	\smallskip
	\noindent\emph{(iii)}
	The geometric weights satisfy
	\[
	s_0=0,\qquad s_1=1,\qquad
	a_k=s_{k+1}-s_k=q^k.
	\]
	The stated parameters and weighted average follow
	immediately. Applying \eqref{eq:ergodic-cor-bound}
	gives the explicit error estimates.
	Furthermore,
	\[
	s_N=\sum_{k=0}^{N-1}q^k\geq q^{N-1},
	\]
	and therefore
	\[
	\frac1{s_N}
	=\frac{q-1}{q^N-1}
	\leq q^{-(N-1)}
	=q\,q^{-N}.
	\]
	Since $q>1$ is fixed, both errors are
	$\mathcal O(q^{-N})$.
\end{proof}

All three rates in Corollary~\ref{cor:ergodic-choices} concern the weighted ergodic output
$\bar x^N$ and are measured in outer iterations.
Their validity requires every primal update to satisfy
\eqref{nice prime map} with the prescribed parameters.
The polynomial policy in part~\textup{(ii)} with $p>1$ and the
geometric policy in part~\textup{(iii)} use growing penalty parameters.
The computational cost of producing each primal update,
including any inner iterations, must therefore be
assessed separately.

\section{Numerical experiments}\label{sec:numerics}
\setlength{\textfloatsep}{14pt plus 2pt minus 2pt}
\setlength{\intextsep}{12pt plus 2pt minus 2pt}
\setlength{\floatsep}{10pt plus 2pt minus 2pt}
In this section, we examine the numerical performance of the proposed
framework on two classes of linearly constrained convex problems
considered by He, Hu, and Fang \cite{he2022inertial}: basis pursuit
and nonnegative quadratic programming. We compare its ergodic and
nonergodic implementations with their inertial accelerated primal-dual
methods (IAPD), and include additional comparison methods for
nonnegative quadratic programming. The experiments examine the
influence of the parameter schedule and the cost of solving the
primal subproblems. All codes are run on a computer equipped with an
Apple M5 Pro processor and 24 GB of memory under MATLAB R2025b.

\medskip
\noindent
\textbf{Implementations and parameter choices.}
We use the proximal ALM realization of the
proposed framework, which we call the accelerated proximal
augmented Lagrangian method (APALM). Given $x^k$ and $\lambda^k$,
the exact primal update is
\begin{equation}\label{eq:ALM}
	x^{k+1}\in\arg\min_{x\in\mathcal{X}}
	\left\{
	f(x)+\langle\lambda^k,Ax-b\rangle
	+\frac{\rho_k}{2}\|Ax-b\|^2
	+\frac{\tau_k}{2}\|x-x^k\|^2
	\right\}.
\end{equation}
Proposition~\ref{prop:proximal-alm-map} shows that the exact update
\eqref{eq:ALM} satisfies \eqref{nice prime map} with $P=Q=I$.
In the experiments, this subproblem is solved approximately
using the stopping criteria specified below.
Throughout the
experiments, we fix $\rho_0=\tau_0=1$ and set
$\rho_k=\rho_0a_k$ and $\tau_k=\tau_0/a_k$.
The ergodic implementation returns\begin{equation}\label{eq:ne-hhf-average}
	\bar x^N=\frac{\sum_{k=0}^{N-1}a_kx^{k+1}}
	{\sum_{k=0}^{N-1}a_k},
\end{equation}
whereas the nonergodic implementation returns $x^N$.
For each $p\in\{1,2,3\}$, let $t_0=1$ and choose $t_k$ from
$t_k^p-t_k^{p-1}=t_{k-1}^p$ for $k\geq1$. Table~\ref{tab:ne-hhf-configurations} lists the eight configurations.
The geometric growth factor is fixed at $1+\eta=1.1$.
These are the polynomial and geometric schedules considered in the
convergence analysis; their outer convergence guarantees require the
corresponding conditions on the primal updates.

\begin{table}[!htbp]
	\centering\small
	\caption{Parameter schedules and reported outputs of the proposed method.}
	\label{tab:ne-hhf-configurations}
	\begin{tabular}{llll}
		\toprule
		Configuration & Parameter & $a_k$ & Output\\
		\midrule
		E1, E2, E3 & $p=1,2,3$ & $t_k^{p-1}$ & $\bar x^N$\\
		N1, N2, N3 & $p=1,2,3$ & $t_k^p$ & $x^N$\\
		EG & $\eta=0.1$ & $(1+\eta)^k$ & $\bar x^N$\\
		NG & $\eta=0.1$ & $(1+\eta)^k$ & $x^N$\\
		\bottomrule
	\end{tabular}
\end{table}
Here, E and N denote the ergodic and nonergodic configurations,
respectively, with outputs $\bar x^N$ and $x^N$.
The polynomial configurations E1-E3 and N1-N3 differ in both
their parameter schedules and their outputs. The geometric
configurations EG and NG use the same parameter schedule and
generate identical primal iterates until either method stops,
differing only in the reported output.

\medskip
\noindent
\textbf{Error measures and subproblem accuracy.}
For a reported point $x$, define the feasibility residual and the
absolute objective error by
\begin{equation*}\label{eq:ne-hhf-errors}
	\mathrm{Res}(x)=\|Ax-b\|,
	\qquad
	\mathrm{Obj}(x)=|f(x)-f^*|,
\end{equation*}
where $f^*$ is an independently computed reference optimal value when
available. 
\Needspace{10\baselineskip}
\subsection{The basis pursuit problem}
\begin{figure}[!htbp]
	\centering
	\setlength{\abovecaptionskip}{6pt}
	\includegraphics[width=\linewidth,trim={18bp 10bp 6bp 18bp},clip]{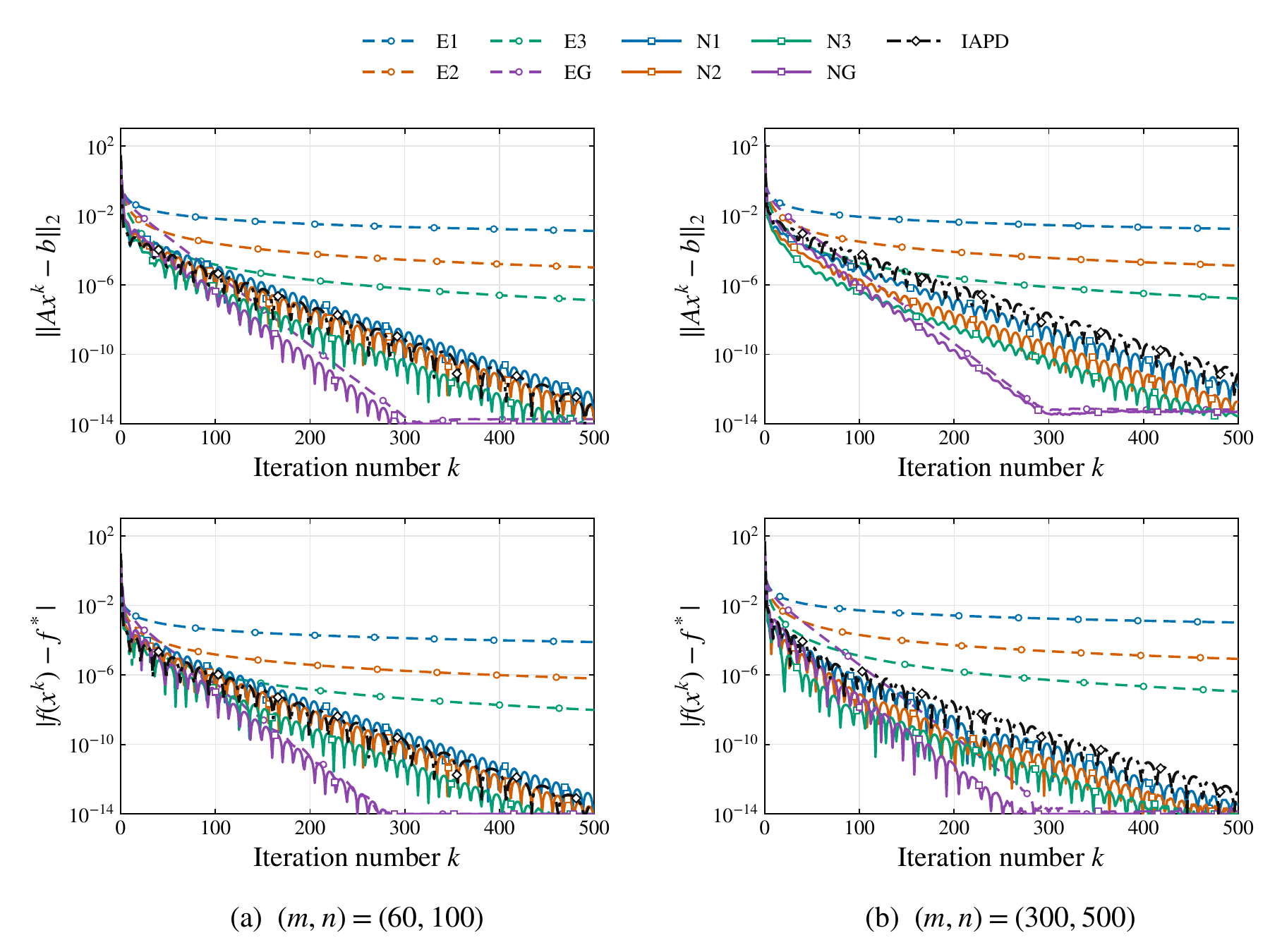}
	\caption{Objective errors and feasibility residuals of APALM and IAPD
		for basis pursuit with different problem sizes.}
	\label{fig:bp-size-comparison}
\end{figure}

We consider the following basis pursuit problem:
\begin{equation*}\label{eq:ne-hhf-bp}
	\min_{x\in\mathbb R^n}\ \|x\|_1
	\quad\text{s.t.}\quad Ax=b,
\end{equation*} 
where $A\in\mathbb{R}^{m\times n}, b\in \mathbb{R}^m $ and $m\leq n$. The number of nonzero elements of the original solution $x^*$ is fixed at $0.1\times n$, and the nonzero
elements are selected randomly in $[-2,2]$. Set $b=Ax^*$.
We compare APALM with the inertial accelerated primal-dual
method (IAPD) \cite{he2022inertial}.
We solve each primal subproblem using the fast iterative
shrinkage-thresholding algorithm (FISTA). At outer iteration $k$,
let $z^{k,j}$ denote the $j$th inner iterate, initialized by
$z^{k,0}=x^k$. The inner loop stops when
\begin{equation*}
\frac{\|z^{k,j}-z^{k,j-1}\|^2}
{\max\{\|z^{k,j-1}\|,1\}}
\leq 10^{-8},
\end{equation*}
or after 100 inner iterations. The final inner iterate defines
$x^{k+1}$. Each run is limited to 500 outer iterations.
Figure~\ref{fig:bp-size-comparison} shows the feasibility residual and
absolute objective error for the two problem sizes.
\FloatBarrier
Figure~\ref{fig:bp-size-comparison} exhibits similar trends for both
problem sizes. Among the polynomial ergodic configurations, increasing
$p$ from $1$ to $3$ reduces both the feasibility residual and the
absolute objective error. At the $500$th iteration, E3 improves on E1
by approximately four orders of magnitude in both measures.
The nonergodic configurations N1--N3 attain substantially smaller
errors than their corresponding ergodic configurations under the
respective parameter schedules. Their errors oscillate, but the
overall envelopes decrease steadily. Compared with IAPD, N2 and N3
reach high accuracy in fewer outer iterations, whereas N1 exhibits
comparable behavior.

The geometric configurations EG and NG exhibit an approximately
linear decrease of their error envelopes on the semilogarithmic
scale over much of the run. NG first reduces both errors below
$10^{-10}$ after $171$ and $205$ outer iterations for the two sizes,
respectively, compared with $262$ and $398$ iterations for IAPD.
EG reaches the same threshold after $213$ and $216$ iterations.
Thus, geometric parameter growth is particularly effective at
attaining high accuracy on these instances. The nearly flat tails
around $10^{-14}$ are affected by floating-point precision and the
plotting threshold, and should not be used to assess asymptotic
rates. 
\Needspace{10\baselineskip}
\subsection{Nonnegative quadratic programming}\label{subsec:ne-hhf-qp}
We consider the nonnegative quadratic program
\begin{equation*}\label{eq:ne-hhf-qp}
	\min_{x\in\mathbb R^n}\ \frac12x^TQx+q^Tx
	\quad\text{s.t.}\quad Ax=b,\quad x\geq0.
\end{equation*}
where $Q\in\mathbb S_+^n$, $q\in\mathbb R^n$,
$A\in\mathbb R^{m\times n}$, and $b\in\mathbb R^m$.
Here, we set $m=100$ and $n=500$,
generate $q$, $B\in\mathbb R^{m\times(n-m)}$, and
$H\in\mathbb R^{n\times n}$ with independent standard Gaussian entries,
and let $A=[B,I_m]$ and $Q=2H^TH$. The components of $b$ are drawn
uniformly from $[0,1]$. 

We retain the IAPD Algorithm~2 of He, Hu, and Fang~\cite{he2022inertial}
with $\alpha=10$, $s=\|Q\|$, and
$M_k=s\|Q\|I$. Two additional methods are tested on exactly the
same instance: the inertial ALM with scaling coefficients of
He, Hu, and Fang~\cite{he2025scaled}, denoted by IALM-S, and the
accelerated linearized ALM of Xu~\cite{xu2017accelerated}, denoted by
ALALM.

For ALALM, we use Algorithm~1 and the parameters of its NNQP
experiment in Section~3.1 of~\cite{xu2017accelerated}. With $j=k+1$,
these are
\begin{equation*}\label{eq:ne-xu-parameters}
	\alpha_j=\frac{2}{j+1},\qquad
	\beta_j=\gamma_j=mj,\qquad
	P_j=\frac{2\|Q\|}{j}I.
\end{equation*}
The smooth quadratic is linearized at
$\widehat x^k=(1-\alpha_j)\bar x^k+\alpha_jx^k$; the augmented
quadratic term is retained. We report the algorithm's aggregate
$\bar x^{k+1}=(1-\alpha_j)\bar x^k+\alpha_jx^{k+1}$ and do not restart.
The multiplier sign is converted to the convention
$\lambda^{k+1}=\lambda^k+\beta_j(Ax^{k+1}-b)$.

\begin{figure}[!htbp]
	\centering
	\setlength{\abovecaptionskip}{6pt}
	\includegraphics[width=\linewidth,trim={18bp 47bp 6bp 9bp},clip]{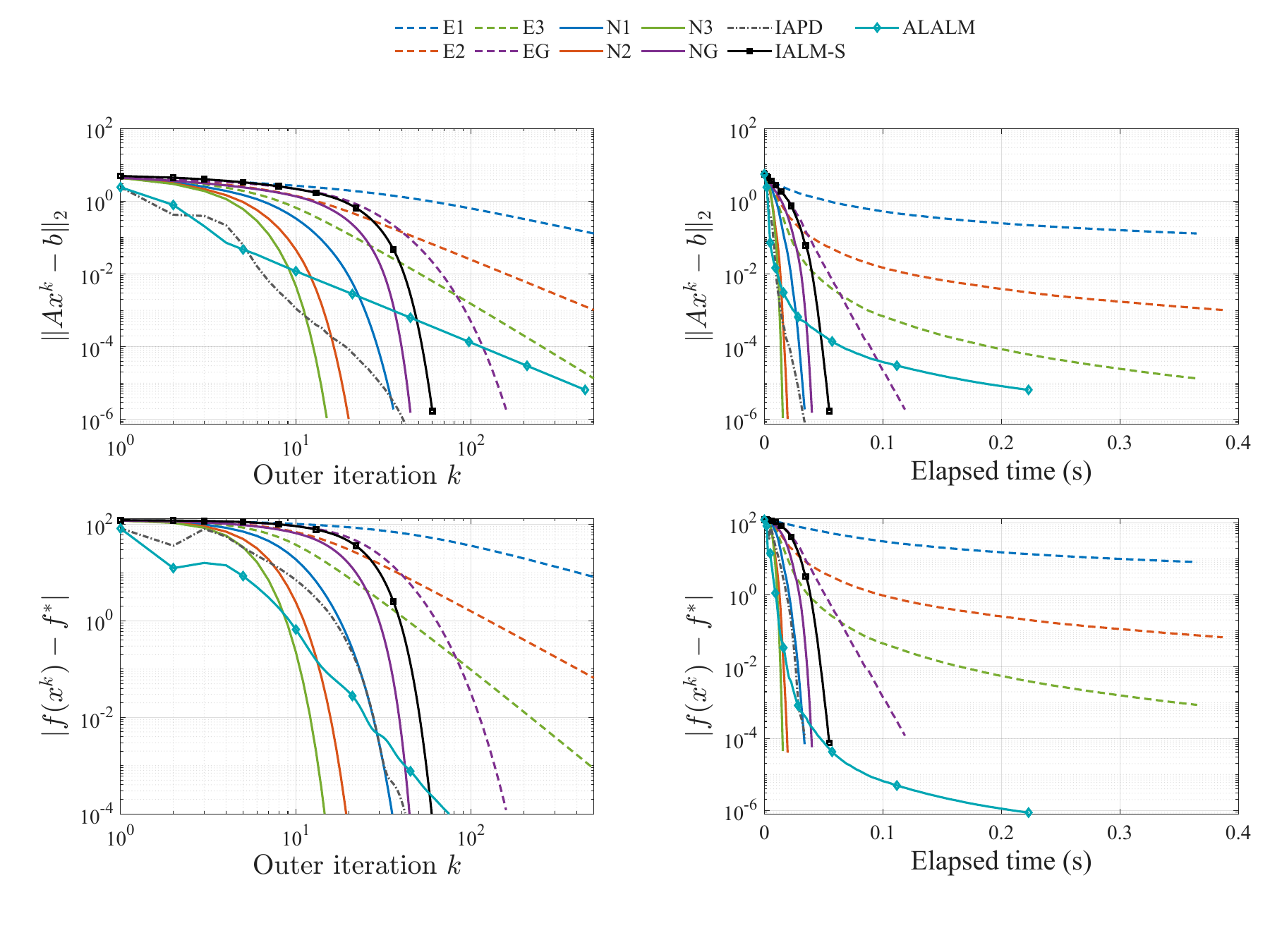}
	\caption{Objective errors and feasibility residuals of APALM, IAPD,
		IALM-S, and ALALM for nonnegative quadratic programming.}
	\label{fig:nnqp-comparison}
\end{figure}

For IALM-S, we implement Algorithm~1 of~\cite{he2025scaled} with
$\gamma=1/2$, $\delta=1$, $P=I/2$, and $\beta_k=(1.1)^k/2$.
Writing $c^k=x^k+(x^k-x^{k-1})/2$, the updates become
\begin{align*}
	x^{k+1}&\approx\arg\min_{u\geq0}\left\{
	f(u)+\langle\lambda^k,Au-b\rangle
	+\frac{\beta_k}{2}\|Au-b\|^2
	+\frac{\beta_k}{2}\|A(u-x^k)\|^2
	+\frac{1}{4\beta_k}\|u-c^k\|^2\right\},\\
	\lambda^{k+1}&=\lambda^k+
	\beta_k\bigl(Ax^{k+1}-b+A(x^{k+1}-x^k)\bigr).
\end{align*}
All NNQP subproblems are solved by the same active-set routine with
a relative KKT tolerance of $10^{-8}$.
For the NNQP timing comparisons, MATLAB is restricted to one
computational thread. Each method is first warmed up for three outer
iterations, which are excluded from the timings. We then perform
three timed repetitions on the same instance, randomizing the method
order in each repetition. Table~\ref{tab:nnqp-comparison} reports the
median elapsed time over these three runs, whereas the time curves
in Figure~\ref{fig:nnqp-comparison} use the first timed run.
Each run is limited to 500 outer iterations and is stopped earlier when
\begin{equation}\label{eq:ne-hhf-qp-stop}
	\mathrm{Err}(u):=\max\left\{
	\frac{\mathrm{Res}(u)}{1+\|b\|},
	\frac{\mathrm{Obj}(u)}{1+|f^*|}
	\right\}\leq10^{-6}.
\end{equation}
Here, the tolerance applies to the normalized errors, whereas the
figure displays their absolute values. For the present instance,
\eqref{eq:ne-hhf-qp-stop} is equivalent to satisfying both
\[
\begin{aligned}
\mathrm{Res}(u)
&\leq(1+\|b\|)\,10^{-6}
 \approx6.55990\times10^{-6},\\
\mathrm{Obj}(u)
&\leq(1+|f^*|)\,10^{-6}
 \approx1.23164\times10^{-4}.
\end{aligned}
\]

Thus, an absolute objective error of order $10^{-4}$ can satisfy the
stopping test, while an absolute feasibility residual of $10^{-4}$
cannot. For example, IAPD terminates with
$\mathrm{Res}=7.60\times10^{-7}$ and
$\mathrm{Obj}=1.03\times10^{-4}$, giving
$\mathrm{Err}=8.39\times10^{-7}$.
Only the lower-left panel of Figure~\ref{fig:nnqp-comparison} has a
display limit of $10^{-4}$; portions of the objective-error curves
below this limit are omitted from that panel. The lower-right panel
extends to $8\times10^{-7}$ and displays the full recorded
objective-error curves. These plotting limits do not determine
termination. Table~\ref{tab:nnqp-comparison} reports
the actual terminal values. Figure~\ref{fig:nnqp-comparison} compares the feasibility residual and
absolute objective error against the number of outer iterations
and elapsed time.

\begin{table}[!htbp]
\centering\small
\setlength{\tabcolsep}{5pt}
\setlength{\belowcaptionskip}{6pt}
\renewcommand{\arraystretch}{1.0}
\caption{NNQP results with normalized stopping tolerance $10^{-6}$.}
\label{tab:nnqp-comparison}
\begin{tabular}{lrrrrr}
\toprule
Method & $K$ & Time (s) & $\mathrm{Res}$ & $\mathrm{Obj}$ & $\mathrm{Err}$\\
\midrule
E1 & $500^\dagger$ & 0.3649 & $1.30\times10^{-1}$ & $8.15\times10^{0}$ & $6.61\times10^{-2}$\\
E2 & $500^\dagger$ & 0.1745 & $1.03\times10^{-3}$ & $6.58\times10^{-2}$ & $5.34\times10^{-4}$\\
E3 & $500^\dagger$ & 0.1727 & $1.35\times10^{-5}$ & $8.65\times10^{-4}$ & $7.02\times10^{-6}$\\
EG & 158 & 0.1186 & $1.88\times10^{-6}$ & $1.20\times10^{-4}$ & $9.77\times10^{-7}$\\
N1 & 36 & 0.0318 & $1.90\times10^{-6}$ & $6.95\times10^{-5}$ & $5.64\times10^{-7}$\\
N2 & 20 & 0.0131 & $1.03\times10^{-6}$ & $4.04\times10^{-5}$ & $3.28\times10^{-7}$\\
N3 & 15 & 0.0100 & $1.09\times10^{-6}$ & $4.47\times10^{-5}$ & $3.63\times10^{-7}$\\
NG & 45 & 0.0404 & $1.54\times10^{-6}$ & $5.74\times10^{-5}$ & $4.66\times10^{-7}$\\
IAPD & 42 & 0.0343 & $7.60\times10^{-7}$ & $1.03\times10^{-4}$ & $8.39\times10^{-7}$\\
IALM-S & 60 & 0.0550 & $1.72\times10^{-6}$ & $7.55\times10^{-5}$ & $6.13\times10^{-7}$\\
ALALM & 446 & 0.2150 & $6.53\times10^{-6}$ & $8.69\times10^{-7}$ & $9.96\times10^{-7}$\\
\bottomrule
\end{tabular}
\par\smallskip
\begin{minipage}{\linewidth}\footnotesize
Time is the median elapsed time over three timed repetitions.
$\dagger$ indicates that the stopping test is not satisfied within
500 iterations.
\end{minipage}
\end{table}
\FloatBarrier
Figure~\ref{fig:nnqp-comparison} and
Table~\ref{tab:nnqp-comparison} show that increasing $p$ improves
the polynomial configurations on this instance. E1--E3 exhibit
progressively smaller terminal errors, although none satisfies
the stopping test within 500 iterations. For the nonergodic
configurations, the required outer iterations decrease from
36 for N1 to 20 for N2 and 15 for N3. N3 achieves the smallest
iteration count and median time among the tested configurations.
The corresponding counts are 42 for IAPD, 60 for IALM-S, and
446 for ALALM. In particular, N3 takes approximately $0.0100$ s,
compared with $0.0343$ s, $0.0550$ s, and $0.2150$ s for these
three methods, respectively, under the common subproblem
implementation.

The geometric configurations EG and NG satisfy the stopping test
after 158 and 45 iterations, respectively. NG is less efficient
than N2 and N3 at this tolerance. The asymptotic growth class
alone does not determine the finite-iteration ordering:
at the fifteenth update, N3 uses $\rho_{14}\approx249.33$,
whereas NG uses $\rho_{14}=1.1^{14}\approx3.80$.
Thus, the polynomial schedule is more aggressive over this
initial part of the run. Moreover, both error components must
be considered when assessing progress. These results compare the stated
implementations on one fixed instance and illustrate the roles
of parameter growth, the reported output, and subproblem cost
in practical performance.

\FloatBarrier

\section{Concluding remarks}\label{sec:conclusion}
We have analyzed a unified Lagrangian-based framework under
a weak primal variational inequality and the standing convexity
and saddle-point assumptions.
The parameter schedules are determined by prescribed weight
sequences, yielding bounds of order $\mathcal O(s_N^{-1})$
for the weighted ergodic output and
$\mathcal O(s_{N-1}^{-1})$ for the last primal iterate,
in terms of both the absolute objective error and the
feasibility residual norm.
The nonergodic analysis applies directly to $x^N$, without
averaging, and establishes multiplier boundedness through
the energy estimate.
Polynomial, geometric, and more rapidly growing weights yield
the corresponding outer-iteration error bounds without
strong convexity or objective smoothness, provided that
each primal update satisfies the weak variational inequality
with the prescribed parameters.
The numerical comparisons illustrate how the output choice,
parameter scaling, and primal-subproblem cost affect practical
performance.
Faster outer-iteration error bounds do not, by themselves,
guarantee lower total computational cost.

\end{document}